\documentclass[12pt]{amsart}

\def\rw{\rightarrow}

\def\N{\mathbb{N}}

\usepackage[square,compress,comma, numbers,sort]{natbib}
\usepackage[colorlinks=true, citecolor=red, linkcolor=blue]{hyperref}
\usepackage{amsfonts,mathtools}
\usepackage{amsmath}
\usepackage{mathrsfs}
\usepackage{graphicx}
\usepackage{subcaption}

\allowdisplaybreaks[4]

\def\SYMB{$\star$~}

\usepackage{amssymb}
\usepackage{color}
\usepackage{float}

\DeclarePairedDelimiterXPP\pk[1]{\mathbb{P}}\{ \}{}{ #1}
\DeclarePairedDelimiterXPP\pr[1]{\mathbb{P}}\{ \}{}{ #1}
\DeclarePairedDelimiterXPP\E[1]{\mathbb{E}}\{ \}{}{	#1}
\DeclarePairedDelimiterXPP\ev[1]{\mathbb{E}}\{ \}{}{ #1}
\DeclarePairedDelimiterXPP\evl[1]{\mathbb{E}}{\lbrace}{\rbrace}{}{#1}
\DeclarePairedDelimiterXPP\pkl[1]{\mathbb{P}}{\lbrace}{\rbrace}{}{#1}
\DeclarePairedDelimiterXPP\var[1]{\mathbb{V}ar}\{ \}{}{ #1}
\DeclarePairedDelimiterXPP\Var[1]{\mathbb{V}ar}\{ \}{}{	#1}
\DeclarePairedDelimiterXPP\cor[1]{\mathbb{C}orr}( ){}{ #1}
\DeclarePairedDelimiterXPP\cov[1]{\mathbb{C}ov}( ){}{ #1}
\DeclarePairedDelimiterXPP\Cov[1]{\mathbb{C}ov}( ){}{ #1}

\usepackage{xparse}

\NewDocumentCommand{\ceil}{s O{} m}{%
	\IfBooleanTF{#1} 
	{\left\lceil#3\right\rceil} 
	{#2\lceil#3#2\rceil} 
}
\NewDocumentCommand{\floor}{s O{} m}{%
	\IfBooleanTF{#1} 
	{\left\lfloor#3\right\rfloor}
	{#2\lfloor#3#2\rfloor}
}

\definecolor{c20}{rgb}{0.,0.7,0.}
\definecolor{c30}{rgb}{0.,0.,1.}
\definecolor{c40}{rgb}{1,0.1,0.7}
\definecolor{c50}{rgb}{1,0,0}
\definecolor{c60}{rgb}{1,0.9,0.1}
\definecolor{c70}{rgb}{0.50,1.00,0.00}

\def\dd#1{{\textcolor{black}{#1}}}
\def\qq#1{{\textcolor{black}{#1}}}

\newtheorem{theo}{Theorem}[section]
\newtheorem{sat}[theo]{Proposition}
\newtheorem{de}[theo]{Definition}
\newtheorem{lem}[theo]{Lemma}

\newtheorem{example}[theo]{Example}
\newtheorem{korr}[theo]{Corollary}
\newtheorem{remark}[theo]{Remark}

\newcommand{\QED}{\hfill $\Box$}

\newcommand{\COM}[1]{}

\def\IF{\infty}

\newcommand{\R}{\mathbb{R}}

\newcommand{\BQN}{\begin{eqnarray}}
\newcommand{\EQN}{\end{eqnarray}}
\newcommand{\BQNY}{\begin{eqnarray*}}
	\newcommand{\EQNY}{\end{eqnarray*}}

\def\CN#1{\textcolor{black}{#1}}

\newcommand{\BS}{\begin{sat}}
	\newcommand{\ES}{\end{sat}}
\newcommand{\BT}{\begin{theo}}
	\newcommand{\ET}{\end{theo}}
\newcommand{\BK}{\begin{korr}}
	\newcommand{\EK}{\end{korr}}

\newcommand{\BEX}{\begin{example}}
	\newcommand{\EEX}{\end{example}}

\newcommand{\BD}{\begin{de}}
	\newcommand{\ED}{\end{de}}

\newcommand{\BIT}{\begin{itemize}}
	\newcommand{\EIT}{\end{itemize}}
\newcommand{\BDI}{\begin{description}}
	\newcommand{\EDI}{\end{description}}

\newcommand{\BRM}{\begin{remark}}
	\newcommand{\ERM}{\end{remark}}

\newcommand{\BEL}{\begin{lem}}
	\newcommand{\EEL}{\end{lem}}

\newcommand{\nelem}[1]{{Lemma \ref{#1}}}
\newcommand{\neprop}[1]{{Proposition \ref{#1}}}
\newcommand{\netheo}[1]{{Theorem \ref{#1}}}

\title[Fractional Brownian motion driven queue]
{Extremal behavior of a \\ fractional Brownian motion driven queue \\ over a random time interval}

\author[K. D\c{e}bicki]{Krzysztof D\c{e}bicki}
\address{Krzysztof D\c{e}bicki, Mathematical Institute\\
        Wroc\l{}aw University\\
        pl.\ Grunwaldzki 2/4, 50-384 Wroc\l{}aw, Poland}
\email{krzysztof.debicki@math.uni.wroc.pl}

\author[K. K\c{e}pczy\'nski]{Krzysztof K\c{e}pczy\'nski}
\address{Krzysztof K\c{e}pczy\'nski, Mathematical Institute, University of Wroc\l aw, pl.\ Grunwaldzki 2/4, 50-384 Wroc\l aw, Poland}
\email{Krzysztof.Kepczynski@math.uni.wroc.pl}

\author[N. Kriukov]{Nikolai Kriukov}
\address{Nikolai Kriukov, Korteweg-de Vries Institute\\
	University of Amsterdam\\
	P.O. Box  94248, 1090 GE  Amsterdam, The Netherlands
}
\email{n.kriukov@uva.nl}

\author[M. Mandjes]{Michel Mandjes}
\address{Michel Mandjes, Mathematical Institute\\
        Leiden University\\
        P.O. Box 9512, 2300 RA Leiden, The Netherlands}
\email{m.r.h.mandjes@math.leidenuniv.nl}

\begin{document}

\begin{abstract}
We study the asymptotic behavior of the exceedance probability of the maximum workload in a stationary fluid queue driven by fractional Brownian motion over a random observation horizon that is independent of the workload process. Specifically, we analyze
\[
\mathbb{P}\left\{\sup_{t\in[0,\mathcal{T}_u]}Q(t)>u\right\},
\]
where the random horizon is of the form \(\mathcal{T}_u=u^\gamma T_u\), with \(T_u\) satisfying suitable distributional and tail regularity conditions. Depending on the scaling exponent \(\gamma\) and the tail behavior of a regulator associated with \(T_u\), we identify several asymptotic regimes and derive exact logarithmic and exact asymptotic characterizations of the exceedance probability as \(u\to\infty\). Our results reveal a rich interplay between the extreme-value behavior of reflected fractional Brownian motion and the tail properties of the independent observation horizon, leading to qualitatively different asymptotic phenomena. These findings extend existing results for deterministic horizons and provide a framework for analyzing extremes of queueing systems observed over random time intervals, including settings motivated by stochastic resetting and random termination mechanisms.

\vspace{3mm}

\vspace{3mm}

\noindent
{\sc Affiliations.} NK is affiliated with the Korteweg-de Vries Institute for Mathematics, University of Amsterdam, Science Park 904, 1098 XH Amsterdam, The Netherlands.

\noindent
KD and KK are affiliated with Mathematical Institute, Wroc\l{}aw University, pl.\ Grunwaldzki 2/4, 50-384 Wroc\l{}aw, Poland.

\noindent
MM is affiliated with the Mathematical Institute, Leiden University, P.O. Box 9512,
2300 RA Leiden,
The Netherlands. MM is also affiliated with Korteweg-de Vries Institute for Mathematics, University of Amsterdam, Amsterdam, The Netherlands; E{\sc urandom}, Eindhoven University of Technology, Eindhoven, The Netherlands; Amsterdam Business School, Faculty of Economics and Business, University of Amsterdam, Amsterdam, The Netherlands.

\vspace{3mm}

\noindent
{\sc Acknowledgments.}
NK and MM are supported by European Union under the EU Horizon 2020 Research and Innovation Program under the Marie Sk\l{}odowska-Curie Grant Agreement, grant no.\ 101034253, and by the NWO Gravitation project {\tiny NETWORKS} under grant agreement no.\ 024.002.003 \includegraphics[height=1em]{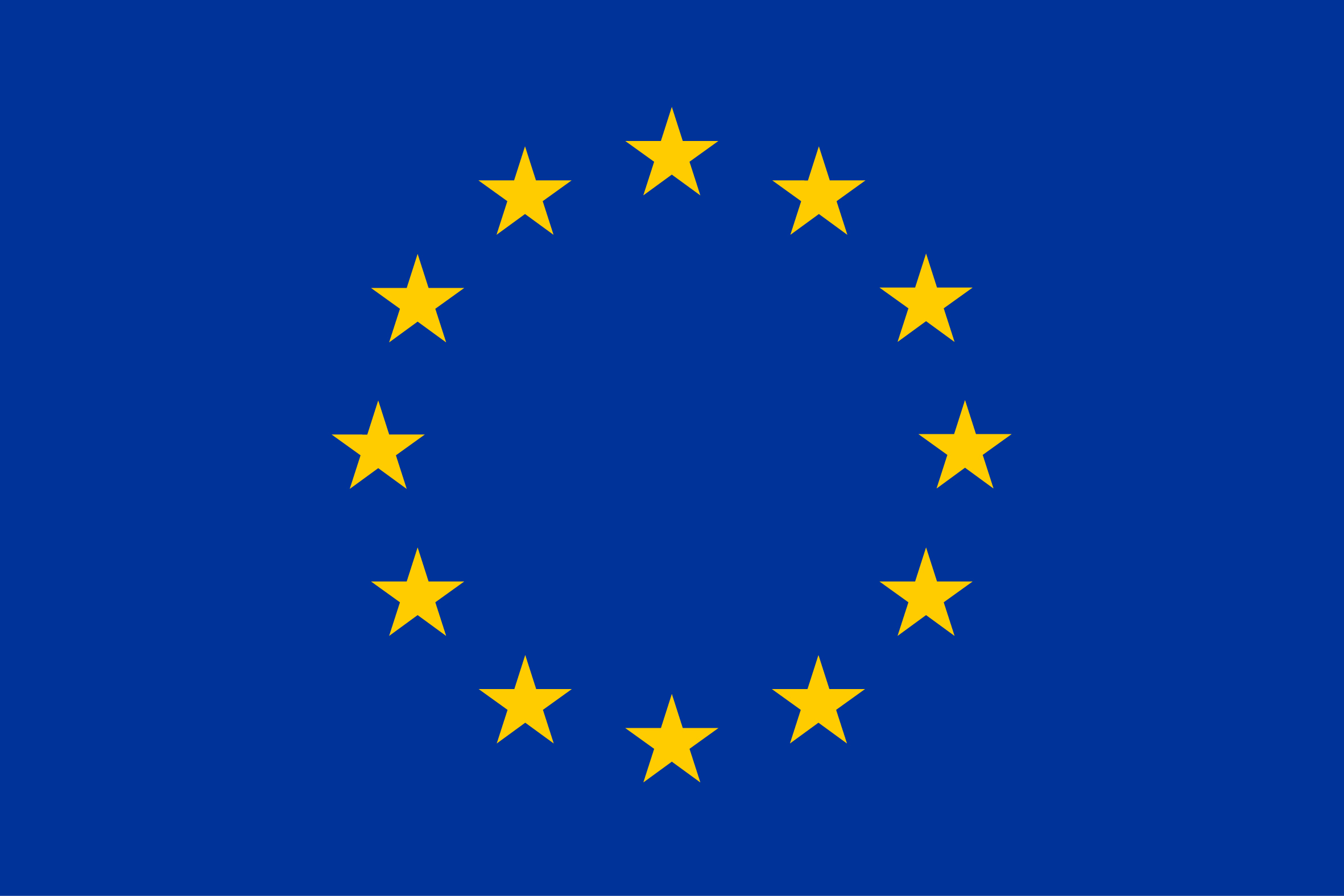}.
KD was partially supported by the National Science Centre, Poland, Grant No
2024/55/B/ST1/01062 (2025-2028).

\end{abstract}

\maketitle

\newpage

\section{Introduction}

Consider a single-node fluid queue with infinite buffer capacity which is fed by a fractional Brownian motion
$\{B_H(t): t \in \R\}$ with Hurst index $H\in(0,1)$ and emptied at rate $c>0$.
The stationary buffer content process $\{Q(t): t\in{\mathbb R}\}$ is defined as the stationary solution
to the \textit{Skorokhod problem} as introduced in \cite{skorokhod1961stochastic, skorokhod1962stochastic}
(see also \cite[Ch. II]{MandjesKrzys}).
Following \cite{reich1958integrodifferential}, this stationary buffer content process
has the following representation: for any $t\in{\mathbb R}$,
\BQNY
    Q(t) = \sup\limits_{s\leq t}\left(B_H(t)-B_H(s)-c(t-s)\right).
\EQNY
The modelling of the input to the fluid queue by fractional Brownian motion was originally motivated by the observation that traffic in communication networks can exhibit self-similar features \cite{willinger1995self}, as well as by theoretical results based on functional limit theorems; see, for instance, \cite{taqqu1997proof}. While these motivations arose primarily in the context of communication networks, similar scaling phenomena and long-range dependence have been identified in various other application domains, further supporting the use of fractional Brownian motion as a flexible modelling framework.

\medskip

While a substantial body of literature focuses on the tail asymptotics of the stationary buffer content distribution ${\mathbb P}(Q(0)>u)$, some attention has also been devoted to extremal functionals of the process $\{Q(t) : t \ge 0\}$, where it is typically assumed that the process is in stationarity. In particular, for various functions $T_u$ tail asymptotics of probabilities of the form $\pr{\inf_{t \in [0,T_u]} Q(t) > u}$ are investigated in \cite{debickiKosinsski2014infimum}, whereas \cite[Thm.\ 5]{piterbarg2001large} establishes exact asymptotics for $\pr{\sup_{t \in [0,T]} Q(t) > u}$. Regarding the latter branch, it was in particular found that, for $H>1/2,$ the celebrated \textit{Piterbarg property} holds; it states that,
\dd{for any given $T>0$,} as $u \to \infty,$ remarkably
\BQNY
    \pr{Q(0)>u} \sim \pkl*{\sup_{t \in [0,T]} Q(t)>u}.
\EQNY


\medskip

The main objective of this paper is to investigate the asymptotics of
\BQN\label{prob}
    p(\mathcal{T}_u; u) := \pkl*{\sup\limits_{t \in [0, \mathcal{T}_u]} Q(t) > u},\label{aim}
\EQN
as $u \to \infty.$ In the setup considered, $\mathcal{T}_u$ is a non-negative random variable, possibly depending on $u,$ but independent of the buffer content process $\{Q(t): t \in{\mathbb R}\}$ (which is assumed to be in stationarity). A motivation to analyze $p(\mathcal{T}_u; u)$ stems from recently investigated models with `resetting' \cite{evans2020stochastic, roy2024queues, pang2025queueing}, where the system is terminated at a random time.

\medskip

We note that for $\mathcal{T}_u$ a {\it  deterministic} function of $u$, the probability $p(\mathcal{T}_u; u)$ was investigated, among others, in \cite{KrzysPeng2015, piterbarg2001large, husler2004limit}.
The following proposition presents existing results that were obtained in \cite[Corollaries 4.1--4.3]{KrzysPeng2015} for such {deterministic} ${\mathcal T}_u$.
Here, we write $\Psi\left(x\right) = 1-\Phi\left(x\right) := \pk{\mathcal{N} > x},$ where $\mathcal{N}$ is a standard normal random variable.
We remind the reader that the standard normal tail satisfies the well-known asymptotic, with $f(u)\sim g(u)$ denoting that $f(u)/g(u)\to 1$ as $u\to\infty$,
\[
\Psi(u)  \sim \frac{1}{\sqrt{2\pi}\, u} e^{-u^2/2}.
\]
Define \[\tau_0 := \frac{H}{c(1-H)},\quad m^{*}(u):=\left(\frac{c}{H}\right)^{H} \left(\frac{u}{1-H}\right)^{1-H} ,\]
and let
\BQN\label{gaussian.constants.A.B}
    ~A := \left(\frac{H}{c(1-H)}\right)^{-H}\frac{1}{1-H},\,\quad B:= \left(\frac{H}{c(1-H)}\right)^{-(H+2)}H.
\EQN
By $\mathcal{H}_{2H}$ we denote the \textit{Pickands constant}, i.e.,
\BQNY
    ~\mathcal{H}_{2H} := \qq{\lim\limits_{T \to \infty}\frac{1}{T}\mathcal{H}_{2H}[T]} \in(0, \infty),
\EQNY
with
\BQNY
    \mathcal{H}_{2H}[T] := \evl*{\exp\left({\sup\limits_{t \in [0,T]} \left(\sqrt{2}B_H(t)-t^{2H}\right)}\right)}, \,\:\:\quad \qq{T \in [0, \infty).}
\EQNY
We note that $\mathcal{H}_{2H} \in (0, \infty)$ for $H \in (0, 1)$ and $\mathcal{H}_{1} = 1;$ see, e.g., \cite{dkebicki2003exact, Pit96}.

\BS\label{col.1}
(i) If $\mathcal{T}_u u^{\frac{1-2H}{H}}
\qq{\to \rho \left(\frac{\sqrt{2}(\tau_0)^{2H}}{1+c\tau_0}\right)^{\frac{1}{H}}}$ as $u\to\infty$, with $\rho\in [0,\IF)$, then
\BQNY
    p(\mathcal{T}_u;u)\sim\mathcal{H}_{2H}[\rho]\,\mathcal{H}_{2H}2^{\frac{H-1}{2H}}\,\sqrt{\frac{A\pi}{B}}\,\frac{(1+c\tau_0)^{\frac{1-H}{H}}}
    {(\tau_0)^{2-H}} \,u^{\frac{(1-H)^2}{H}} \,\Psi\left(Au^{1-H}\right).
\EQNY
(ii) If $\mathcal{T}_u u^{\frac{1-2H}{H}}\rw \IF$ and  $\mathcal{T}_u=o(e^{\beta_1 (m^{*}(u))^2})$  with $\beta_1 \in(0, 1/2)$, then
 \BQNY
    p(\mathcal{T}_u;u)\sim(\mathcal{H}_{2H})^2\,2^{\frac{H-2}{2H}}\,\sqrt{\frac{A\pi}{B}}\,\frac{(1+c\tau_0)^{\frac{2-H}{H}}}
    {(\tau_0)^{4-H}} \,\mathcal{T}_u \,u^{\frac{(2-H)^2 -2}{H}}\,\Psi\left(Au^{1-H}\right).
 \EQNY
\ES

The main objective of this paper is to characterize the asymptotic behavior, as $u\to\infty$, of
the probability
$p(\dd{\mathcal{T}_u[\gamma]};u),$
where
\begin{equation}\label{tu}
    \mathcal{T}_u[\gamma] := u^{\gamma}T_u,
\end{equation}
with $\gamma\in\mathbb{R}$ and $(T_u)_{u>0}$ a sequence of random variables independent of the process $\{Q(t):t\in\mathbb{R}\}$.

\dd{We say that sequence $(T_u)_{u>0}$ is \textit{$(\beta,T)$}-regular
if
\begin{eqnarray}
{\lim_{u \to \infty} \sup_{s \ge t(u)} \left| \frac{\mathbb{P}\!\left\{ {T_u} > s \right\}}
     {u^{\beta}\mathbb{P}\{T > s\}} - 1 \right| = 0}\label{tail_regulator}
\end{eqnarray}
for some $\beta\ge0$, a random variable $T$},
\qq{and some function $t(u)\to\infty$, such that
$t(u) = \exp(o(u^{2(1-H)}))$,  as $u\to\infty$.}

We consider three classes of sequences $(T_u)_{u>0}$, differing in tail-heaviness and leading to qualitatively different asymptotics of \eqref{aim}:
\begin{enumerate}
    \item[\textbf{D1:}] $T_u\to_{\rm d} T$ as {$u\to\infty$  and $\lim\limits_{A\to\infty}\limsup\limits_{u\to\infty}\E{T_u\mathbb{I}(T_u>A)}=0$};
    \item[\textbf{D2:}] $(T_u)_{u>0}$ is $(\beta,T)$-regular with $\beta\ge0$ and
     a regularly varying random variable $T$ with index $\alpha \in (0,1)$;
    \item[\textbf{D3:}] $(T_u)_{u>0}$ is $(\beta,T)$-regular with $\beta\ge0$ and
     a slowly varying random variable $T$.
\end{enumerate}
For the definitions of regular and slow variation, see e.g.\ \cite{BI1989}.
\dd{To avoid tedious case distinctions and simplify the exposition, we assume throughout the remainder of the paper that $\pr{T=0}=0$.
}

\BEX {\em
We present some examples of sequences $(T_u)_{u>0}$ that belong to classes
\textbf{D1}, \textbf{D2}, and \textbf{D3} respectively.\\
1) Suppose that $T_u\equiv T$ for all $u\ge 0$. Then,
\textbf{D1} reduces to $\E T<\infty$. Clearly, if $T$ is
a regularly varying random variable 
(a slowly varying random variable),
then $(T_u)_{u>0}$ is $(0,T)$-regular.

\noindent \qq{
2) Let $(T_i)_{i\in\N}$ be a sequence of iid random variables distributed as a random variable $T$, and let $b>0$.
If $T$ is a regularly or slowly varying random variable, then
\[
{T}_{u} := \sum_{i=1}^{\lfloor u^{b}\rfloor}T_i\]
is $(b,T)$-regular provided \eqref{tail_regulator} holds with a threshold satisfying $\log t(u)=o(u^{2(1-H)})$.
Accordingly, if $\E T<\infty$, then
\[
{T}_{u} := \frac{1}{\lfloor u^{b}\rfloor}\sum_{i=1}^{\lfloor u^{b}\rfloor}T_i\]
 satisfies \textbf{D1} with deterministic limit $\E T$.
}}
 \hfill $\spadesuit$
\EEX
The literature on the maximum value of stationary workload processes over random time intervals independent of the process itself appears to be relatively limited. Most existing results concern maxima taken over busy periods or regenerative cycles. In such settings, the random time interval is intrinsically linked to the workload process itself: a busy period starts when the workload becomes positive and ends when it returns to zero. Consequently, the length of the interval is strongly dependent on the trajectory of the workload. Observe that in our setting of reflected fractional Brownian motion, busy periods are an ill-defined concept.

As mentioned, a number of works analyze the largest value attained during such a cycle, often referred to as the \emph{cycle maximum}. Notable examples include \cite{AsmussenPerry1992} and the survey-style discussion in \cite{Asmussen1998}. These works exploit the regenerative structure of queues to study quantities of the form
\[
\sup_{0 \le t \le C} Q(t),
\]
where $C$ denotes the duration of a busy cycle and $Q(t)$ the workload process. By analyzing the distribution of such cycle maxima and combining it with classical extreme-value arguments for regenerative processes, asymptotic results for extreme workload levels can be obtained.

For the case of independently sampled intervals, there are some results in Cohen \cite{Cohen1982}. For the case of the M/G/1 queue, his Eqns.\ (5.76)--(5.79) provide expressions for the Laplace-Stieltjes transform of the largest value attained by the workload process over an exponentially distributed interval. It is noted that these expressions can be significantly simplified using the concept of scale function \cite[Ch. VIII]{kyprianou2006introductory}.


\section{Main results}

In this section, we present our main results: the exact asymptotics of \eqref{aim} as $u \to \infty$. \CN{The analysis is divided into three cases, depending on the probabilistic properties of the random variable $T$} \dd{defined in {\bf D1-D3} respectively}. Specifically, if $T$ satisfies \textbf{D1}, its distribution influences the asymptotics through a constant.
Under \textbf{D2}, the regularly varying index of $T$ affects the logarithmic asymptotics, leading to heavier (though still exponentially decaying) tails. Finally, when $T$ satisfies \textbf{D3}, the asymptotic behavior becomes substantially heavier; in particular, \CN{$p(\mathcal{T}_u[\gamma]; u)$} may itself be regularly varying.
The results below formalize these distinctions and highlight the crucial role of the tail heaviness of $T$ in determining the exact asymptotics of \CN{$p(\mathcal{T}_u[\gamma]; u)$} as $u \to \infty.$ Proofs of these results are provided in Section \ref{proofs}.

\subsection{Integrable random time horizon.}

In scenario \textbf{D1}, the distribution of the random variable $T$ contributes to the asymptotic behavior only via a constant. Meanwhile, the relationship between \CN{$\gamma$ and $\frac{2H-1}{H}$} determines which scenario in \neprop{col.1} applies, which affects the polynomial factor as well. Define $\mathcal{C}_H := 2 ^{-\frac{1}{2H}} \left(\frac{c}{H}\right)^{2} (1-H)^{\frac{2H-1}{H}}$.

\BT\label{tw1} Suppose that \dd{$(T_u)_{u>0}$} 
satisfies $\textbf{D1}$, and $\gamma \in \mathbb{R}.$ As $u \to \infty,$
\BQNY
    ~p\left(\CN{\mathcal{T}_u[\gamma]}; u\right)  \sim
    \begin{cases}
        \mathcal{H}_{2H}2^{\frac{H-1}{2H}}\sqrt{\frac{A\pi}{B}}\frac{(1+c\tau_0)^{\frac{1-H}{H}}} {(\tau_0)^{2-H}} u^{\frac{(1-H)^2}{H}} \Psi\left(Au^{1-H}\right) , & \text{ if } \CN{\gamma} < \frac{2H-1}{H},\\
       \CN{\ev{\mathcal{H}_{2H}\left[ \mathcal{C}_{H} T\right]}}\, \mathcal{H}_{2H}2^{\frac{H-1}{2H}}\sqrt{\frac{A\pi}{B}}\frac{(1+c\tau_0)^{\frac{1-H}{H}}} {(\tau_0)^{2-H}} u^{\frac{(1-H)^2}{H}} \Psi\left(Au^{1-H}\right), & \text{ if } \CN{\gamma} = \frac{2H-1}{H},\\
        \ev{T}(\mathcal{H}_{2H})^22^{\frac{H-2}{2H}}\sqrt{\frac{A\pi}{B}}\frac{(1+c\tau_0)^{\frac{2-H}{H}}} {(\tau_0)^{4-H}} u^{\CN{\gamma} + \frac{(2-H)^2 -2}{H}}\Psi\left(Au^{1-H}\right), & \text{ if }  \CN{\gamma} > \frac{2H-1}{H}.
    \end{cases}
\EQNY
\ET
\BRM
\em From the above theorem, it can be checked that,
if $(T_u)$ satisfies \textbf{D1} and $\gamma\neq(2H-1)/H$,
the asymptotics derived in \netheo{tw1} takes the following form, as $u \to \infty,$
\BQNY
    ~\CN{p({\mathcal T}_u[\gamma]; u)} \sim p(u^{\gamma} \,\ev{T}; u),
\EQNY
where the right hand side of the above asymptotics follows from \neprop{col.1}.
\dd{Intuitively, this result states that the random deviations of
\CN{${\mathcal T}_u[\gamma]$} from the mean value \CN{$\ev{{\mathcal T}_u[\gamma]}\sim u^{\gamma} \,\ev{T}$}
do not influence the probability that the queue $Q$ gets large within the time window $[0, \CN{{\mathcal T}_u[\gamma]}]$.
The most probable scenario is that
\CN{${\mathcal T}_u[\gamma]$} behaves like its average, while the queueing process $Q$ has to demonstrate its abnormal activity within this time domain.\\
\noindent
As a result, the random variable \CN{${\mathcal T}_u[\gamma]$} does not affect the {\it logarithmic} asymptotics of the probability $p(\CN{{\mathcal T}_u[\gamma]}; u)$. Indeed, for $\beta \ge 0, \,\gamma \in \mathbb{R},$
\BQNY
    \log p(\CN{{\mathcal T}_u[\gamma]}; u)\sim -\frac{1}{2} A^2 u^{2(1-H)} \sim \log p(1; u),
\EQNY
as $u \to \infty$, independently of \CN{$\gamma$} and the characteristics of the random variable $T$. \\
\noindent
As an aside, we note that a related phenomenon arises in \cite{Mariska}, where tail asymptotics are determined in a setting involving two competing timescales. This provides another example in which the interplay between distinct temporal scales plays a key role in determining the asymptotic behavior of rare events.}
\hfill $\spadesuit$

\ERM
\CN{In some special cases, the exact asymptotics given in \netheo{tw1} can be expressed explicitly.}
\BEX\label{rem.b1.expdist} \em
Suppose that $T$ is exponentially distributed with parameter $\lambda>0$,
and let $\gamma\in\mathbb R$, $H=\frac12$. Define
\[
\xi(\lambda):=\frac{c^2+\lambda+c\sqrt{c^2+2\lambda}}{\lambda},
\]
\[
\bar\xi(\lambda):=
2\frac{c^2+\lambda}{\lambda}\Phi\left(\frac{c}{\sqrt\lambda}\right)
+c\sqrt{\frac{2}{\lambda\pi}}
 \exp\left(-\frac{c^2}{2\lambda}\right).
\]
As $u\to\infty$,
\[
p(u^\gamma T;u)\sim e^{-2cu}
\begin{cases}
1,&\gamma<0,\\
\xi(\lambda),&\gamma=0,\\
\dfrac{2c^2}{\lambda}u^\gamma,&\gamma>0,
\end{cases}
\]
and for any $\beta>0$, with iid $T_i$ distributed as $T$, 
\[
p\left(u^\gamma\sum_{i=1}^{\lfloor u^\beta\rfloor}T_i;u\right)\sim e^{-2cu}
\begin{cases}
1,&\gamma+\beta<0,\\
\bar\xi(\lambda),&\gamma+\beta=0,\\
\dfrac{2c^2}{\lambda}u^{\gamma+\beta},&\gamma+\beta>0.
\end{cases}
\]

The above expressions are verified in Section \ref{proofs}.
\hfill$\spadesuit$
\EEX

\subsection{Regularly varying random time horizon.}

In scenario \textbf{D2}, the contribution of the event that the random time horizon $T$ attains large values is essential. More precisely, the asymptotic behavior is driven by the event that $T$ exceeds the threshold
\begin{equation}
    \label{defnu}
    N(u) := u/p(u;u).
\end{equation}

\qq{
Define
\BQN\label{gaussian.constants.c2.h}
\kappa:=2^{-1/H}\left(\frac{H}{c(1-H)}\right)^{-2}
\sqrt{\frac AB}\,\mathcal H_{2H}^{\,2}A^{2/H-2},
\qquad h:=\frac{2(1-H)^2}{H}-1.
\EQN
Recall that, by \neprop{col.1}(ii), we have, as $u \to \infty,$ with $\kappa , \, h$ and $A$ as defined in \eqref{gaussian.constants.c2.h} and \eqref{gaussian.constants.A.B},
}
\BQN
    N(u) \sim \frac{1}{\kappa } \,u^{-h}\,e^{\frac{1}{2}A^2u^{2(1-H)}}.\label{N(u)}
\EQN
Let $\Gamma(\cdot)$ denote the \textit{Gamma function}, i.e., $\Gamma(z) := \int_{0}^{\infty}x^{z-1}e^{-x}{\rm d}x.$
\BT\label{tw3} Suppose that  \dd{$(T_u)_{u>0}$ satisfies {\bf D2}}, and  fix \CN{$\gamma \in \mathbb{R}.$}
Then, as $u \to \infty,$
\BQNY
    p(\CN{\mathcal{T}_u[\gamma]}; u) \sim \Gamma(1-\alpha) \,\CN{u^{\beta}\pr{T > u^{-\gamma} N(u)}}.
\EQNY
\ET
\BRM \em
\dd{
In order to get an interpretation of the result in Theorem \ref{tw3}, let us suppose that
$\mathcal{T}_u[\gamma]=u^\gamma \sum_{i=1}^{u^\beta}T_i$, with iid $T_i$.
If   $\sum_{i=1}^{u^\beta}T_i$ satisfies \textbf{D2},
the most probable way for $Q$ to exceed high level $u$ is that one of $T_i$, $i=1,...,u^{\beta}$
gets larger than $u^{-\gamma} N(u)$. In this case, the time window is sufficiently large that the usual random fluctuations of the queueing process $Q$ over the time interval $[0, {\mathcal T}_u[\gamma]]$ lead to it reaching the threshold $u$  \qq{with a probability bounded away from zero.} Since ${\mathcal T}_u[\gamma]$ consists of  $u^\beta$ independent $T_i$, the {\it one big jump} phenomenon of regularly varying random variables explains the polynomial prefactor in the asymptotics.
\\
\noindent In this scenario, the index of regular variation $\alpha$  affects the logarithmic asymptotics of $p(\mathcal{T}_u; u),$ while the dependence of $\qq{{\mathcal T}_u[\gamma]}$ on $u$ does not. Concretely, for $\beta \ge 0, \, \gamma \in \mathbb{R},$
\BQNY
    \log p(\qq{{\mathcal T}_u[\gamma]}; u) \sim -\frac{1}{2} A^2\, \alpha \,u^{2(1-H)} \sim \alpha \log p(1; u).
\EQNY
as $u \to \infty$, independent of $\beta$ and $\gamma$.
}
\hfill$\spadesuit$
\ERM
\subsection{Slowly varying random time horizon.}
In scenario \textbf{D3}, a crucial role is played by the following asymptotic equivalence: as $u \to \infty,$ with \CN{${\mathcal T}_u[\gamma]$} defined in \eqref{tu},
\BQNY
    \CN{\pr{{\mathcal T}_u[\gamma]>N(u)}\sim u^\beta\pr{T>u^{-\gamma}N(u)}.}
\EQNY
\BT\label{tw4}
\dd{Suppose that
$(T_u)_{u>0}$  is $(\beta, T)$-regular, and satisfies \textbf{D3} with $\beta\ge0$ and $t(u)$, and fix $\gamma\in \R$.
If
\begin{eqnarray}
\label{condition.d3}
\lim_{u \to \infty} u^{\beta}\,\pr{T > t(u)} = 0,
\end{eqnarray}
then, as $u\to \infty$,
\BQNY
    p(\CN{\mathcal{T}_u[\gamma]}; u) \sim \CN{u^{\beta}}\CN{\pr{T > u^{-\gamma} N(u)}}.
\EQNY}
\ET
\BRM \em
In the slowly varying regime (i.e., assuming that \dd{conditions of Theorem \ref{tw4}} are in place), the asymptotics of $p(\CN{\mathcal{T}_u[\gamma]};u)$ are much heavier than in scenarios \textbf{D1} and \textbf{D2}. For example, if $\beta < 2(1-H),$ $\gamma \in \mathbb{R}$ and $T$ satisfies $\pr{T>u} \sim ({\log(u)})^{-1}$ as $u \to \infty,$ then
\BQNY
    p(\CN{{\mathcal T}_u[\gamma]}; u) \sim \frac{2}{A^2} u^{\beta - 2(1-H)}
\EQNY
as $u \to \infty,$ where $A$ was defined in \eqref{gaussian.constants.A.B}. \hfill $\spadesuit$
\ERM

\COM{\CN{\it Proof.} \CN{Using integration by parts
\begin{align*}
    \mathbb{E}\bigl\{f(\xi)\mathbb{I}(\xi\in[a,b])\bigr\} &= \int_0^{\infty}\pk{f(\xi)\mathbb{I}(\xi\in[a,b]) > x}{\rm d}x \\
    &= \int_0^{f(a)}\pk{\xi\in[a,b]}{\rm d}x + \int_{f(a)}^{f(b)}\pk{f(\xi)\mathbb{I}(\xi\in[a,b]) > x}{\rm d}x\\
    &= f(a)\pk{\xi\in[a,b]}{\rm d}x + \int_{f(a)}^{f(b)}\pk{f(\xi)> x}{\rm d}x - \int_{f(a)}^{f(b)}\pk{f(\xi)>x,\,\xi\not\in[a,b]}{\rm d}x\\
    &= f(a)\pk{\xi\in[a,b]}{\rm d}x + \int_{a}^{b}f^{\prime}(x)\pk{\xi> x}{\rm d}x - \int_{f(a)}^{f(b)}\pk{\xi > b}{\rm d}x\\
    &= \int_a^{b} f^{\prime}(x)\pk{\xi>x}{\rm d}x + f(a)\pk{\xi\geq a} - f(b)\pk{\xi>b}
\end{align*}
Hence, the claim follows.
\QED}}

\section{Proofs}\label{proofs}
We begin this section by \CN{two} elementary, but highly useful, \CN{lemmas}.
\BEL \label{lem:union}
For any \CN{$a,b,u>0$}  we have \CN{$p(ab; u) < (a+1) \,p(b; u).$}
\EEL

{\it Proof.} We first observe that, for any \CN{$a,b,u>0$}, the assumed stationarity gives
\[p(\CN{\lceil a \rceil b};u)
=
{\mathbb P}\left(\bigcup_{i=1}^{ \CN{\lceil a \rceil}} \left\{ \sup_{t\in [(i-1)\CN{b},i\CN{b}]} Q(t)>u\right\}\right)
\le
\sum_{i=1}^{ \CN{\lceil a \rceil}} {\mathbb P}\left(\sup_{t\in [(i-1)\CN{b},i \CN{b}]} Q(t)>u\right)
=
\CN{\lceil a \rceil}\, p(\CN{b};u).\]
As a result,
$p(\CN{ab};u)
\le
p( \CN{\lceil a \rceil b};u)
\le
\CN{\lceil a \rceil} \,p(\CN{b};u) \le \CN{(a+1)} \,p(\CN{b};u),$
thus proving the claim. \QED

\medskip

The next lemma is an elementary integration by parts formula.
\BEL\label{fragment_exp}
\CN{For any non-negative random variable $\xi$, non-negative increasing
continuously derivable function $f(\cdot)$ and $0\leq a\leq b<\infty$
\begin{align*}
    \mathbb{E}\bigl\{f(\xi)\mathbb{I}(\xi\in[a,b])\bigr\} = \int_a^{b} f^{\prime}(x)\pk{\xi>x}{\rm d}x + f(a)\pk{\xi\geq a} - f(b)\pk{\xi>b}.
\end{align*}}
\EEL
\qq{
For the interval $(a,b]$, the formula in Lemma \ref{fragment_exp}
holds with $f(a)\pk{\xi>a}$ in place of $f(a)\pk{\xi\geq a}$.}
\subsection{Proof of \netheo{tw1}} \CN{Let} $0<A_0<A_\infty<\infty$ \CN{such that $\pk{T=A_0} = \pk{T=A_{\infty}}=0$} and $\qq{I_1 :=[0, A_0],\, I_2 := (A_0, A_\infty],\, I_3 := (A_\infty, \infty)}.$ \CN{Then we split initial probability $p(\mathcal{T}_u[\gamma];u)$ into the following sum}
\BQNY
    \pkl*{\sup\limits_{t \in [0, \CN{\mathcal{T}_u[\gamma]}]} Q(t) > u} = \sum_{m = 1}^{3} \pkl*{\sup\limits_{t \in [0, \CN{\mathcal{T}_u[\gamma]}]} Q(t) > u, \CN{T_u \in I_m}} =: \sum_{m=1}^{3} \mathcal{P}_m(u).
\EQNY
We proceed by showing that the contribution due to $I_2$ dominates (in that the contributions due to $I_1$ and $I_3$ become asymptotically negligible, after taking the limits $A_0 \downarrow 0$ and $A_\infty \uparrow \infty$).
In the following, we \CN{denote for any $u,x>0$
\begin{align*}
    f_u(x) = p(u^{\gamma}x;u)/p(u^{\gamma};u),
\end{align*}
and }intensively use that, due to \neprop{col.1}, for each $x>0$ we have
\BQN
f(x):=\lim_{u\to\infty}\CN{f_u(x)}
=\begin{cases}
        1, & \text{ if } \gamma < \frac{2H-1}{H},\\
      {\displaystyle \frac{\mathcal{H}_{2H}[\mathcal{C}_H x]}{\mathcal{H}_{2H}[\mathcal{C}_H]}} , & \text{ if } \gamma  = \frac{2H-1}{H},\\
        x, & \text{ if }  \gamma  > \frac{2H-1}{H},
    \end{cases}\label{f_0}
\EQN
\CN{and, as $f_u(\cdot)$ is non-decreasing for any $u>0$, the convergence \eqref{f_0} is uniform for $x\in [A_0,A_{\infty}]$.}

\SYMB {\textit{Asymptotics of} $\mathcal{P}_1(u).$} \CN{Combining \textbf{D1} with} (\ref{f_0}), it straightforwardly follows
that
\BQN
    \frac{\mathcal{P}_1(u)}{p(u^{\gamma};u)}
    &\le&
    \pr{\CN{T_u}\le A_0}
    \frac{p(u^{\gamma} A_0;u)}{p(u^{\gamma};u)}
    \to
    \pr{T\le A_0} f(A_0),
\EQN
as $u\to\infty$.

\SYMB {\textit{Asymptotics of} $\mathcal{P}_2(u).$} \CN{Using that function $f(\cdot)$ is continuous, convergence \eqref{f_0} is uniform for $x\in[A_0,A_{\infty}]$, \dd{distributional} convergence $T_u\to T$ as $u\to\infty$ and the fact that $\pk{T=A_0} = \pk{T=A_{\infty}} = 0$ we have that, as $u\to\infty$, 
\begin{align*}
    \qq{f_u(T_u)}\,\mathbb{I}(\qq{T_u\in(A_0,A_{\infty}]}) \qq{\,\xrightarrow[]{\rm d}\,} f(T)\,\mathbb{I}(\qq{T\in(A_0,A_{\infty}]}).
\end{align*}}
By \CN{\nelem{lem:union}}, for \CN{any $u>0$},
\BQNY
    \sup_{x \in [A_0, A_\infty]} \CN{f_u(x)} \CN{\le \sup_{x \in [A_0, A_\infty]} (x+1) \le A_{\infty}+1}.
\EQNY
Thus, 
\BQNY
    ~~\lim_{u\to\infty}\frac{\mathcal{P}_2(u)}{p(u^{\gamma}; u)} = \lim_{u\to\infty}\CN{\E{f_u(T_u)\mathbb{I}(\qq{T_u\in(A_0,A_{\infty}]})} = \E{f(T)\mathbb{I}(\qq{T\in(A_0,A_{\infty}]})}.}
\EQNY

\SYMB {\textit{Asymptotics of} $\mathcal{P}_3(u).$}
By Lemma \ref{lem:union}, we have \CN{for all $u>0$}
\BQNY
    \frac{\mathcal{P}_3(u)}{p(u^{\gamma};u)} = \CN{\E{f_u(T_u)\mathbb{I}(\qq{T_u>A_{\infty}})} \le \E{(T_u+1)\mathbb{I}(\qq{T_u>A_{\infty}})}}.
\EQNY
\CN{Assumption \textbf{D1} gives
$\lim_{A_\infty\to\infty}\limsup_{u\to\infty}{\mathcal{P}_3(u)}/{p(u^{\gamma};u)}=0$.
} Since $\qq{\ev{f(T)} \le 1+\ev{T} < \infty},$
 the claim follows by taking $A_0 \downarrow 0$ and $A_\infty \uparrow \infty$.
\QED
\subsection{Proof of Example \ref{rem.b1.expdist}}
\CN{In both cases we use the finite-interval Pickands constant
$\mathcal{H}_{1}[x]$.}
Applying Lemma 2.2 in \cite{debicki2008note} for $x>0$,
\BQNY
    \mathcal{H}_{1}[x]
    = (x+2)\Phi\left(\sqrt{\frac{x}{2}}\right)
      + \sqrt{\frac{x}{\pi}}\exp\left(-\frac{x}{4}\right).
\EQNY
\CN{Hence, $\bar\xi(\lambda)=\mathcal{H}_{1}[2c^2/\lambda]$
follows straightforwardly. For
$\xi(\lambda)=\ev{\mathcal{H}_{1}[2c^2T_1]}$,}
where $T_1$ is exponentially distributed with parameter $\lambda$,
we obtain
\BQNY
    \ev{\mathcal{H}_{1}[2c^{2}T_1]}
    &=&
    \int_{0}^{\infty}\lambda e^{-\lambda x}
        \mathcal{H}_{1}[2c^{2}x]\,{\rm d}x
    \\
    &=&
    \int_{0}^{\infty}\lambda e^{-\lambda x}
    \left(
        (2c^{2}x+2)\Phi\left(\sqrt{\frac{2c^{2}x}{2}}\right)
        +\sqrt{\frac{2c^{2}x}{\pi}}
          \exp\left(-\frac{2c^{2}x}{4}\right)
    \right){\rm d}x
    \\
    &=&
    \int_{0}^{\infty}\frac{\lambda}{2c^{2}}
        \exp\left(-\frac{\lambda}{2c^{2}}x\right)
    \left(
        (x+2)\Phi\left(\sqrt{\frac{x}{2}}\right)
        +\sqrt{\frac{x}{\pi}}\exp\left(-\frac{x}{4}\right)
    \right){\rm d}x
    \\
    &=&
    \int_{0}^{\infty}\frac{\lambda}{2c^{2}}
        \exp\left(-\frac{\lambda}{2c^{2}}x\right)
        (x+2)\Phi\left(\sqrt{\frac{x}{2}}\right){\rm d}x
    \\
    &+&
    \int_{0}^{\infty}\frac{\lambda}{2c^{2}}
        \exp\left(-\frac{\lambda}{2c^{2}}x\right)
        \sqrt{\frac{x}{\pi}}\exp\left(-\frac{x}{4}\right)
        {\rm d}x
    =: I_1+I_2.
\EQNY
By integration by parts,
\BQNY
    I_1
    &=&
    -\left[
        \left(x+2\frac{c^2+\lambda}{\lambda}\right)
        \exp\left(-\frac{\lambda}{2c^{2}}x\right)
        \Phi\left(\sqrt{\frac{x}{2}}\right)
    \right]\bigg|_{x=0}^{x=\infty}
    \\
    &-&
    \int_{0}^{\infty}
        \left(-\left(x+2\frac{c^2+\lambda}{\lambda}\right)\right)
        \exp\left(-\frac{\lambda}{2c^{2}}x\right)
        \frac{1}{4\sqrt{\pi}}x^{-1/2}
        \exp\left(-\frac{x}{4}\right){\rm d}x
    \\
    &=&
    \frac{c^2+\lambda}{\lambda}
    +\frac{1}{4\sqrt{\pi}}
        \int_{0}^{\infty}x^{1/2}
        \exp\left(-\frac{2\lambda+c^2}{4c^{2}}x\right)
        {\rm d}x
    \\
    &+&
    \frac{c^2+\lambda}{2\lambda\sqrt{\pi}}
        \int_{0}^{\infty}x^{-1/2}
        \exp\left(-\frac{2\lambda+c^2}{4c^{2}}x\right)
        {\rm d}x
\EQNY
and
\BQNY
    I_2
    =
    \frac{\lambda}{2c^{2}\sqrt{\pi}}
    \int_{0}^{\infty}x^{1/2}
        \exp\left(-\frac{2\lambda+c^2}{4c^{2}}x\right)
        {\rm d}x.
\EQNY
Since, for any $A>0$,
\BQNY
    \int_{0}^{\infty}x^{-1/2}e^{-Ax}\,{\rm d}x
    =\sqrt{\pi}A^{-1/2}
    \quad\text{and}\quad
    \int_{0}^{\infty}x^{1/2}e^{-Ax}\,{\rm d}x
    =\frac{\sqrt{\pi}}{2}A^{-3/2},
\EQNY
we obtain
\BQNY
    \ev{\mathcal{H}_{1}[2c^{2}T_1]}
    &=&
    \frac{c^2+\lambda}{\lambda}
    +\frac{1}{\sqrt{\pi}}
        \left(\frac14+\frac{\lambda}{2c^{2}}\right)
        \frac{\sqrt{\pi}}{2}
        \left(\frac{2\lambda+c^2}{4c^{2}}\right)^{-3/2}
    \\
    &+&
    \frac{c^2+\lambda}{2\lambda\sqrt{\pi}}
        \sqrt{\pi}
        \left(\frac{2\lambda+c^2}{4c^{2}}\right)^{-1/2}
    \\
    &=&
    \frac{c^2+\lambda}{\lambda}
    +\left(\frac{2\lambda+c^2}{4c^{2}}\right)^{-1/2}
    \left(
        \frac{2\lambda+c^2}{8c^{2}}
        \left(\frac{2\lambda+c^2}{4c^{2}}\right)^{-1}
        +\frac{c^2+\lambda}{2\lambda}
    \right)
    \\
    &=&
    \frac{c^2+\lambda}{\lambda}
    +\frac{c(c^2+2\lambda)}
           {\lambda\sqrt{2\lambda+c^2}}
    \\
    &=&
    \frac{c^2+\lambda+c\sqrt{2\lambda+c^2}}{\lambda}
    =\xi(\lambda).
\EQNY
This completes the calculation of the constants.
\QED

\subsection{Proof of Theorem \ref{tw3}}
As before, we pick $A_0,A_\infty\in\R$ such that $0<A_0<A_\infty<\infty$ \CN{and $\pk{T=A_0} = \pk{T=A_{\infty}}=0$}. In addition, we define \[I_1(u) := [0, A_0 N(u)], \quad \qq{I_2(u): = (A_0 N(u), A_\infty N(u)],\quad I_3(u):=(A_\infty N(u), \infty)},\] with $N(u)$ as given in \eqref{defnu}. In our proof, we rely on the decomposition
\BQNY
    \pkl*{\sup\limits_{t \in [0, \CN{\mathcal{T}_u[\gamma]}]} Q(t)> u}
    = \sum_{m = 1}^{3} \pkl*{\sup\limits_{t \in [0,\CN{\mathcal{T}_u[\gamma]}]} Q(t) > u, \CN{\mathcal{T}_u[\gamma]} \in I_m(u)} =: \sum_{m=1}^{3} \mathcal{P}_m(u).
\EQNY
Below we separately analyze the asymptotics of $\mathcal{P}_1(u),\, \mathcal{P}_2(u)$ and $\mathcal{P}_3(u), $ as $u \to \infty,$ showing that the contribution of $\mathcal{P}_2(u)$ dominates (after taking the limits $A_0 \downarrow 0$ and $A_\infty \uparrow \infty$, that is).
\newline\SYMB {\textit{Asymptotics of $\mathcal{P}_1(u).$}} We obtain, \CN{applying Lemmas \ref{lem:union} and \ref{fragment_exp}},
\qq{
\BQNY
    \mathcal{P}_1(u) &=& \CN{\mathbb{E}\biggl\{p(\CN{\mathcal{T}_u[\gamma]};u)\mathbb{I}(\CN{\mathcal{T}_u[\gamma]}\in I_1)\biggr\}} \\
    &\leq&  \frac1{N(u)} \CN{\mathbb{E}\biggl\{(\CN{\mathcal{T}_u[\gamma]} + u)\mathbb{I}(\CN{\mathcal{T}_u[\gamma]}\in I_1)\biggr\}}\\
     &=& \frac1{N(u)}\CN{\left(u\pk{\CN{\mathcal{T}_u[\gamma]}\in I_1} + \int_0^{A_0 N(u)}\mathbb{P}\biggl\{\CN{\mathcal{T}_u[\gamma]} > x\biggr\}{\rm d}x - A_0 N(u) \pk{\CN{\mathcal{T}_u[\gamma]} > A_0 N(u)}\right).}
\EQNY
}

\CN{Using Assumption \textbf{D2}, for some $C>0$, function $t(u)$ defined in Assumption \textbf{D2} and large enough $u$ we have}
\BQNY
    \lefteqn{\int_{0}^{A_0 N(u)} \pr{\CN{\mathcal{T}_u[\gamma]} >x} {\rm d}x =  \CN{u^{\gamma}\int_{0}^{A_0 u^{-\gamma} N(u)} \pr{\CN{T_u} >x} {\rm d}x}}\\
    &&=\CN{u^{\gamma}}\int_{0}^{t(u)} \pr{\CN{T_u}  >x} {\rm d}x + \CN{u^{\gamma}}\int_{t(u)}^{A_0\CN{u^{-\gamma}} N(u)} \pr{ \CN{T_u}  >x} {\rm d}x\\
    &&\le \CN{u^{\gamma}}t(u) + C \CN{u^{\gamma+\beta}}\int_{t(u)}^{A_0 \CN{u^{-\gamma}} N(u)}  \pr{\CN{T  >x} } {\rm d}x.
\EQNY
By Karamata’s theorem  \cite[Proposition 1.5]{BI1989} we obtain, as $u \to \infty,$
\BQNY
    \int_{0}^{A_0\, u^{-\gamma} \,N(u)} \pr{T>x} {\rm d}x \sim \frac{1}{1- \alpha}A_0 u^{-\gamma} N(u) \pr{T > A_0 u^{-\gamma}N(u)}.
\EQNY

\qq{
The asymptotic relation \eqref{N(u)}, regular variation and $\log t(u)=o(u^{2(1-H)})$ imply that, as $u\to\infty$, $$u^{\gamma}t(u) = o\bigl(A_0 N(u)u^{\beta}\pk{T>A_0 u^{-\gamma}N(u)}\bigr).$$
Also, $p(u;u)=o(u^\beta\pk{T>u^{-\gamma}N(u)})$. Thus, for some constant $C_{\circ}$ as $u\to\infty$
\begin{align*}
    \mathcal{P}_1(u)\leq p(u;u)+\frac1{N(u)} \frac{C_{\circ}}{1-\alpha} A_0 N(u)u^{\beta}\pk{T>A_0 u^{-\gamma}N(u)} \sim \frac{C_{\circ}}{1-\alpha} A_0^{1-\alpha}u^{\beta} \pk{T> u^{-\gamma}N(u)}.
\end{align*}
}

\SYMB {\textit{Asymptotics of $\mathcal{P}_2(u).$}} Let $\epsilon>0.$ Applying \nelem{lem2}, for sufficiently large $u$,
\CN{\begin{align*}
    (1-\epsilon)\E*{\left(1-e^{-\frac{\CN{\mathcal{T}_u[\gamma]}}{N(u)}}\right)\mathbb{I}(\CN{\mathcal{T}_u[\gamma]}\in I_2)} \leq {\mathcal P}_2(u)\leq (1+\epsilon)\E*{\left(1-e^{-\frac{\CN{\mathcal{T}_u[\gamma]}}{N(u)}}\right)\mathbb{I}(\CN{\mathcal{T}_u[\gamma]}\in I_2)}
\end{align*}
Using \nelem{fragment_exp},
\begin{align*}
\E*{\left(1-e^{-\frac{\CN{\mathcal{T}_u[\gamma]}}{N(u)}}\right)
\mathbb{I}(\CN{\mathcal{T}_u[\gamma]}\in I_2)}
&= \int_{A_0}^{A_{\infty}} e^{-x}
    \pk*{\CN{\mathcal{T}_u[\gamma]}>xN(u)}\,{\rm d}x
    \:+
\\[-1mm]
&\hspace{-1.8cm} \left(1-e^{-A_0}\right)
    \qq{\pk{\CN{\mathcal{T}_u[\gamma]}> A_0N(u)}}-\left(1-e^{-A_{\infty}}\right)
    \pk{\CN{\mathcal{T}_u[\gamma]}>A_{\infty}N(u)}.
\end{align*}
Next, according to Assumption \textbf{D2}, using that $A_0u^{-\gamma}N(u)>t(u)$ for large enough $u$} we have
\BQNY
    \lim_{u \to\infty} \sup_{x\in[A_0, A_\infty]}\left| \frac{\pr{\CN{T_u}>x u^{-\gamma} N(u)}}{\CN{u^{\beta}}\pr{\CN{T}>x u^{-\gamma} N(u)}} - 1 \right| = 0.
\EQNY
Hence, as $u\to\infty,$ $$\int_{A_0}^{A_\infty}e^{-x}\pk{\CN{\mathcal{T}_u[\gamma]}>x N(u) }\,{\rm d}x  \sim \CN{u^{\beta}}\int_{A_0}^{A_\infty}e^{-x}\pk{\CN{T>xu^{-\gamma} N(u)}}\,{\rm d}x.$$

Then,  \cite[Theorem 1.5.2]{BI1989} gives, as $u \to \infty,$
\BQNY
    \CN{\int_{A_0}^{A_\infty}e^{-x}\pk{T>x u^{-\gamma} N(u)}\,{\rm d}x \sim  \pk{T> u^{-\gamma} N(u)} \int_{A_0}^{A_\infty}e^{-x} x^{-\alpha}\,{\rm d}x.}
\EQNY
Upon combining the above, and recalling that under $\textbf{D2}$ we have that $T$ is regularly varying with index $\alpha \in (0,1)$, we conclude that for any $\epsilon>0$,
\begin{align*}
    \liminf\limits_{u \to \infty} \frac{\mathcal{P}_2(u)}{ \CN{u^{\beta}\pk{T> u^{-\gamma} N(u)}}} &\geq \left( 1-\epsilon \right) \left[\int_{A_0}^{A_\infty}e^{-x}x^{-\alpha}{\rm d}x - \left(1-e^{-A_\infty}\right)A_\infty^{-\alpha} \right],\\
    \limsup\limits_{u \to \infty} \frac{\mathcal{P}_2(u)}{\CN{u^{\beta}\pk{T> u^{-\gamma} N(u)}}} &\leq \left( 1+\epsilon \right) \left[\int_{A_0}^{A_\infty}e^{-x}x^{-\alpha}{\rm d}x + \left(1-e^{-A_0}\right)A_0^{-\alpha} \right].
\end{align*}
\SYMB {\textit{Asymptotics of $\mathcal{P}_3(u).$}} \CN{Using Assumption \textbf{D2}, due to \eqref{tail_regulator}, bearing in mind that $t(u) < A_{\infty}u^{-\gamma}N(u)$ for large enough $u$,} we have the following upper bound, as $u \to \infty,$ again using that $T$ is regularly varying with index $\alpha$,
\BQNY
    \mathcal{P}_3(u) \leq \pr{\CN{\mathcal{T}_u[\gamma]} > A_\infty N(u)} \sim  \CN{u^{\beta}\pr{T > A_{\infty} u^{-\gamma} N(u)}} \sim \CN{A_\infty^{-\alpha}u^{\beta}} \pr{T > u^{-\gamma} N(u)}.
\EQNY

\qq{
The bounds above show that the contributions of
$\mathcal P_1(u)$ and $\mathcal P_3(u)$ are asymptotically negligible in comparison to $\mathcal P_2(u)$ after letting
$A_0\downarrow0$ and $A_\infty\uparrow\infty$, respectively.
Passing $A_0 \downarrow 0, A_\infty \uparrow \infty$ and
$\epsilon \downarrow 0$, we obtain, as $u\to\infty$,
\BQNY
p(\mathcal T_u[\gamma];u)
\sim\Gamma(1-\alpha)u^\beta\pr{T>u^{-\gamma}N(u)}.
\EQNY
This completes the proof.}
\QED

\subsection{Proof of Theorem \ref{tw4}}
As before, \CN{$0<A_0<A_\infty$.} We have
\BQNY
    p(\CN{\mathcal{T}_u[\gamma]}; u) \ge p(A_\infty N(u); u) \,\pr{\CN{\mathcal{T}_u[\gamma]}>A_\infty N(u)} =: p(A_{\infty}N(u); u)\, \mathcal{P}_1(u)
\EQNY
and
\BQNY
    p(\CN{\mathcal{T}_u[\gamma]}; u) \le \CN{\mathbb{E}\bigl\{p(\CN{\mathcal{T}_u[\gamma]};u)\mathbb{I}(\CN{\mathcal{T}_u[\gamma]}\leq A_0 N(u))\bigr\}} + \pr{\CN{\mathcal{T}_u[\gamma]}> A_0 N(u)} =: \mathcal{P}_2(u) + \mathcal{P}_3(u).
\EQNY
\SYMB {\textit{Asymptotics of} $p(A_\infty N(u);u)$.} \nelem{lem2} implies that, as $u \to \infty,$
\BQNY
    p(A_\infty N(u);u) \sim 1-e^{-A_\infty}.
\EQNY
\SYMB {\textit{Asymptotics of} $\mathcal{P}_1(u)$ and $\mathcal{P}_3(u)$.} \CN{Assumption \textbf{D3}} for $t(u)$ satisfying Assumption (\ref{condition.d3}) gives, as $u\to\infty$,
\BQNY
    \mathcal{P}_1(u) &\sim& \CN{u^{\beta}}\CN{\pr{T>A_\infty u^{-\gamma} N(u)}} \sim \CN{u^{\beta}}\CN{\pr{T> u^{-\gamma} N(u)},}\\
    \mathcal{P}_3(u) &\sim& \CN{u^{\beta}}\CN{\pr{T>A_0 u^{-\gamma} N(u)}} \sim \CN{u^{\beta}}\CN{\pr{T> u^{-\gamma} N(u)}}.
\EQNY

\SYMB {\textit{Asymptotics of} $\mathcal{P}_2(u)$.}
\CN{Applying Lemma \ref{lem:union} with block length $u$, and Lemma \ref{fragment_exp},}
\BQNY
    \mathcal{P}_2(u) &=& \CN{\mathbb{E}\bigl\{p(\CN{\mathcal{T}_u[\gamma]};u)\mathbb{I}(\CN{\mathcal{T}_u[\gamma]}\leq A_0 N(u))\bigr\}} \leq \frac1{N(u)} \CN{\mathbb{E}\bigl\{(\CN{\mathcal{T}_u[\gamma]}+u)\mathbb{I}(\CN{\mathcal{T}_u[\gamma]}\leq A_0 N(u))\bigr\}}\\
    &= &\frac1{N(u)} \CN{\left( \int_0^{A_0N(u)}\pk{\CN{\mathcal{T}_u[\gamma]}>x}{\rm d}x - A_0N(u)\pk{\CN{\mathcal{T}_u[\gamma]}>A_0N(u)}+ u\pk{\CN{\mathcal{T}_u[\gamma]}\leq A_0N(u)}\right)} \\
    &\leq& \frac1{N(u)}\left(\int_{0}^{A_0 N(u)} \pk{\CN{\mathcal{T}_u[\gamma]}>x}{\rm d}x +u\right).
\EQNY

Further, for $t(u)$ following from \CN{Assumption \textbf{D3}} and the corresponding $C>0,$ we have
\begin{align*}
    ~~\int_{0}^{A_0 N(u)}& \pr{\CN{\mathcal{T}_u[\gamma]} >x} \,{\rm d}x = \CN{u^{\gamma}\int_0^{A_0u^{-\gamma}N(u)}}\pk{T_u>x}{\rm d}x\\
    &~~=\CN{u^{\gamma}}\int_{0}^{t(u)} \pr{\CN{T_u}  >x}\, {\rm d}x + \CN{u^{\gamma}}\int_{t(u)}^{A_0\CN{u^{-\gamma}} N(u)} \pr{\CN{T_u} >x}\, {\rm d}x\\
    &~~\le \CN{u^{\gamma}}t(u) + C\CN{u^{\beta+\gamma}} \int_{t(u)}^{A_0\CN{u^{-\gamma}} N(u)} \CN{\pr{T  >x } \,{\rm d}x}.
\end{align*}
By Karamata’s theorem  \cite[Proposition 1.5.8]{BI1989} we obtain, as $u \to \infty,$ recalling that $(\ref{condition.d3})$ applies,
\BQNY
    \int_{0}^{A_0 u^{-\gamma} N(u)} \pr{T>x} \,{\rm d}x \sim A_0 u^{-\gamma} N(u) \,\pr{T > A_0 u^{-\gamma}N(u)}.
\EQNY
\CN{Asymptotic relation \eqref{N(u)}, slow variation and $\log t(u)=o(u^{2(1-H)})$ imply that, as $u\to\infty$, $$u^{\gamma}t(u) = o\bigl(A_0 u^{\beta}N(u)\pk{T>A_0 u^{-\gamma}N(u)}\bigr).$$}
Also, $p(u;u)=o(u^\beta\pr{T>u^{-\gamma}N(u)})$. \CN{Thus, we obtain} the following asymptotic upper bound for $\mathcal{P}_2(u)$: as $u\to\infty,$
\BQNY
    \mathcal{P}_2(u) \leq A_0\CN{(C+1) \,u^{\beta} \pr{T>A_0 u^{-\gamma} N(u)}}\bigl(1+o(1)\bigr) \sim A_0\CN{(C+1)\,u^{\beta}\pr{T>u^{-\gamma}N(u)}}.
\EQNY
Hence, with $R_u=u^\beta\pr{T>u^{-\gamma}N(u)}$,
\BQNY
\liminf_{u\to\infty}\frac{p(\mathcal T_u[\gamma];u)}{R_u}
\geq1-e^{-A_\infty},\qquad
\limsup_{u\to\infty}\frac{p(\mathcal T_u[\gamma];u)}{R_u}
\qq{\leq1+A_0(C+1).}
\EQNY

Passing $A_0 \downarrow 0$ and $A_\infty \uparrow \infty$ we obtain, as $u \to \infty,$ the claimed asymptotics.
\QED

\section{Auxiliary results}\label{proofs.auxiliary.lemmas}

The following auxiliary results play an important role in the analysis of the asymptotics of \eqref{aim} when $T$ satisfies {\bf D2} or {\bf D3}.
In this section, we use the notation introduced above.


As demonstrated below, the asymptotics of \eqref{aim} for rapidly increasing intervals converges to the tail distribution function of an exponential random variable. The line of reasoning follows the one of \cite[Theorem 1]{husler2004limit}.
\BEL\label{lem2}
Let $0<A_0<A_\infty<\infty.$ Then
\begin{equation}
    \lim_{u\to\infty}\sup_{x\in[A_{0}, A_{\infty}]} \left|\frac{p(x N(u);u)}{1-e^{-x}}-1\right|=0.
  \label{stated_lemma42}
\end{equation}
\EEL

{\it Proof.}
Let $0<A_0<A_\infty<\infty$
and
\[
\kappa=
2^{-1/H}\left(\frac{H}{c(1-H)}\right)^{-2}
\sqrt{\frac AB}\,\mathcal H_{2H}^{\,2}A^{2/H-2},
\qquad
n(u)=Au^{1-H},
\qquad
h=\frac{2(1-H)^2}{H}-1.
\]
Define
\[ Z_u(s, \tau) := \frac{B_H\left(u(s+\tau\right))-B_H (su)}{\tau^Hu^H \nu(\tau)}\]
and $\nu(\tau) := \tau^{-H}+c \tau^{1-H}.$
As pointed out in \cite{piterbarg2001large}, with
\BQNY
{\mathfrak p}_u(V):= \pkl*{\sup_{(s,\tau) \in V} Z_u(s,\tau)> u^{1-H}}
\EQNY
for $V\subset {\mathbb R}_+\times{\mathbb R}_+ $,
we have
\[
p(xN(u); u) = {\mathfrak p}_u\left(\left[0,x {N(u)/}{u}\right]\times {\mathbb R}_+\right).
\]
Note that the distribution of the field $\left\{Z_u(s, \tau): s, \tau\geq 0 \right\}$ does not depend on $u.$ For the sake of brevity, we consistently write $Z(s, \tau) = Z_u(s, \tau).$ Furthermore, note that the field $Z(s, \tau)$ is stationary in $s,$ but not in $\tau.$
We proceed by outlining the strategy of the proof, which consists of six main steps, each requiring a separate argument; we adopt this approach to make the proof maximally transparent.
\newline \SYMB {\textit{Step $1.$}}
Define, with $A$ as given in \eqref{gaussian.constants.A.B}, \[\tau_0 := \frac{H}{c(1-H)},\quad \tau^{*}(u) := \frac{\log(Au^{1-H})}{Au^{1-H}}.\]
We show that the domain $(s,\tau)\in \left[0,x {N(u)/}{u}\right]\times {\mathbb R}_+$
can be restricted to a narrow strip around the line $\tau = \tau_0$, in that the remaining region does not contribute to the asymptotics of $p(xN(u); u)$. More precisely, with $J\left(\tau_0\right) := \{\tau: |\tau-\tau_0| \leq \tau^{*}(u)\}$, we aim to show that
\begin{equation}\label{step.1}
\lim_{u \to \infty}
\sup_{x \in [A_0, A_\infty]}
\left|
\mathfrak{p}_u([0, x\,N(u)/u]\times {\mathbb R}_+)
-\mathfrak{p}_u([0, x\,N(u)/u]\times J(\tau_0))
\right|
= 0.
\end{equation}

\SYMB {\textit{Step $2.$}}
Let $\delta>0,$ and define
\[K_x(u) := \left\lfloor\frac{x N(u)}{n(u)\, u}\right\rfloor,\,\:\: n(u) := A u^{1-H}.\]
We reduce the `domain' $[0, x\,N(u)/u]\times J(\tau_0)$ to the union of the separated intervals $I_k$: with
\begin{align*}
I_k
    &:= \big[(k-1) n(u),\, k n(u)-\delta \big) \times J(\tau_0).
\end{align*}
for $k=1,\dots, K_x(u)$, we show
\BQN\label{step.2}
    \lim_{u \to \infty}\sup_{x\in[A_{0}, A_{\infty}]}
    \left|\mathfrak{p}_u([0, x\,N(u)/u]\times J(\tau_0))-\mathfrak{p}_u\bigg(\bigcup_{k \leq K_x(u)} I_k\bigg)\right| = 0.
\EQN

\SYMB {\textit{Step $3.$}}
Let \[q := q(u) = d u^{-\frac{1-H}{H}},\quad d := d(u) = 1/\log \left( \log\left(N(u)\right) \right).\]  We define the grid points
$
    s_{k,l} := (k-1)n(u)+lq$ and $\tau_j = \tau_0 + j q$
for $j \in \mathbb{Z}$, $l \in{\mathbb N}_0$, $k \in{\mathbb N}$, and let
\BQNY
\mathcal R:=\bigcup_{k\geq1}\{(s_{k,l},\tau_j)\in I_k:j\in\mathbb Z,\ l\in\mathbb N_0\}.
\EQNY
In this step we further reduce the domain, in that we argue that we can replace $\bigcup_{k \leq K_x(u)} I_k$ by its counterpart  on the grid points:
\BQN\label{step.3}
    \lim_{u \to \infty}\sup_{x\in[A_{0}, A_{\infty}]}
    \left|\mathfrak{p}_u\bigg(\bigcup_{k \leq K_x(u)} I_k\bigg)-\mathfrak{p}_u\bigg(\bigcup_{k \leq K_x(u)} I_k\cap {\mathcal R}\bigg)\right| = 0.
\EQN
\SYMB {\textit{Step $4.$}}
The goal of this step is to establish that the maxima of $Z(s,\tau)$ over the sets $\{ I_k \cap \mathcal{R} : k \leq K_x(u)\}$ are asymptotically independent:
\BQN\label{step.4}
  \lim_{u \to \infty}\sup_{x\in[A_{0}, A_{\infty}]}
    \left|\left(1-\mathfrak{p}_u\bigg(\bigcup_{k \leq K_x(u)} I_k\cap {\mathcal R}\bigg)\right)-\prod_{k=1}^{K_x(u)}{{(1-\mathfrak{p}_u( I_k\cap {\mathcal R}))}}\right|=0.
\EQN
\SYMB {\textit{Step $5.$}}
As in Step $3,$ we prove that the suprema of $Z(s,\tau)$ on the sets $I_k$ are asymptotically equivalent to the maxima of $Z(s,\tau)$ on $I_k \cap \mathcal{R}$:
\BQN\label{step.5}
   \lim_{u \to \infty}\sup_{x\in[A_{0}, A_{\infty}]}
    \left|\prod_{k=1}^{K_x(u)}{{(1-\mathfrak{p}_u( I_k\cap {\mathcal R}))}}
    -\prod_{k=1}^{K_x(u)}{{(1-\mathfrak{p}_u( I_k))}}\right|=0.
\EQN
\SYMB {\textit{Step $6.$}}
We show that the product of the cumulative distribution functions of the supremum of $Z(s, \tau)$ on the sets $I_k$ asymptotically behaves as a constant that depends on $x$:
\BQN\label{step.6}
    \lim_{u \to \infty}\sup_{x\in[A_{0}, A_{\infty}]}
    \left|\frac{\prod_{k=1}^{K_x(u)}{{(1-\mathfrak{p}_u( I_k))}}}{\exp(-x)}-1\right|=0.
\EQN
Once we have established the above six steps, we conclude that \eqref{stated_lemma42} applies.
Below we provide their full proofs.
\newline\SYMB {\textit{Proof of Step $1.$}}
Observe that
\BQNY
    \mathcal{Q}_1(u) &:=& \mathfrak{p}_u\big([0, x\,N(u)/u]\times J(\tau_0)\big)\leq\mathfrak{p}_u\big([0, x\,N(u)/u]\times {\mathbb R}_+\big)\\
    &\leq& \mathfrak{p}_u\big([0, x\,N(u)/u]\times J(\tau_0)\big)  +
    \mathfrak{p}_u\big([0, x\,N(u)/u]\qq{\times ({\mathbb R}_+\setminus J(\tau_0))}\big)\\
    &=:& \mathcal{Q}_1(u) + \mathcal{Q}_2(u).
\EQNY
It is now sufficient to show that, uniformly in $x \in[A_0, A_\infty]$,
\BQN
    \mathcal{Q}_2(u)= o(1),\quad u\to\infty. \label{p2_negl}
\EQN
Indeed, by \cite[Lemma 2]{piterbarg2001large} there exists a constant $C>0$ such that for any $u$ and any $x \in [A_0, A_\infty]$
\begin{align*}
    \mathcal{Q}_2(u) &\leq C \,{A_\infty} \frac{N(u)}{u} \left(A u^{1-H}\right)^{\frac{2}{H}} \exp\left({-\frac{1}{2} A^{2} u^{2(1-H)} - \frac{B}{2A} \log^{2}\left(A u^{1-H}\right) }\right),
\end{align*}
which in combination with (\ref{N(u)}) confirms  (\ref{p2_negl}).
\newline \SYMB {\textit{Proof of Step $2.$}} Recall the definition of $I_k$ and in addition denote
\begin{align*}
 I_k^{*}
     &:= \big[k n(u)-\delta,\, k n(u) \big) \times J(\tau_0), \quad
 I_{K_x(u)+1}
    := \Big[K_x(u) n(u),\, x \frac{N(u)}{u} \Big] \times J(\tau_0).
\end{align*}
Note that
\BQNY
     {\mathcal Q}'_1(u) &:=& \mathfrak{p}_u\Big(\displaystyle \bigcup_{k \leq K_x(u)} I_k\Big)
     \leq \mathfrak{p}_u([0, x\,N(u)/u]\times J(\tau_0))\\&\leq &\mathfrak{p}_u\Big(\displaystyle \bigcup_{k \leq K_x(u)} I_k\Big) +  \mathfrak{p}_u\Big(\displaystyle \bigcup_{k \leq K_x(u)} I^*_k\Big)+
     \mathfrak{p}_u\Big( I_{K_x(u)+1}\Big) =: {\mathcal Q}'_1(u) + {\mathcal Q}'_2(u) + {\mathcal Q}'_3(u).
\EQNY
Observe that it is sufficient to show that ${\mathcal Q}'_2(u)=o(1)$ and ${\mathcal Q}'_3(u)=o(1)$,
as $u \to \infty,$ uniformly for $x \in [A_0, A_\infty].$
Applying \cite[Corollary 2]{husler2004limit}, {for some positive constants $C, \tilde{C}$}, we obtain the following asymptotic upper bounds, as $u \to \infty$:
\BQNY
    {\mathcal Q}'_2(u) &\leq &\sum\limits_{k \leq K_x(u)} {\mathfrak p}_u(I_k^*) = K_x(u)\,{\mathfrak p}_u(I_1^*)  \\
    &\leq& K_x(u) \,C \delta \,u^{2\frac{(1-H)^2}{H}} \exp\left({-\frac{1}{2}A^2 u^{2(1-H)}}\right)
\qq{    \le C\,\frac{x N(u)}{n(u) u}} \,\delta u^{2\frac{(1-H)^2}{H}} \exp\left({-\frac{1}{2}A^2 u^{2(1-H)}}\right)\\
    &\leq& \delta \tilde{C}\, \frac{A_\infty}{n(u)}  = 
    o(1)
\EQNY
and
\BQNY
    {\mathcal Q}'_3(u) & \leq & p(n(u)u;u)=o(1),
\EQNY
uniformly for $x \in [A_0, A_\infty].$
\newline \SYMB {\textit{Proof of Step $3.$}}
Let $w := u^{1-H}$ and $\eta:=d^H.$ Then
\begin{align*}
    0 &\leq \pkl*{\sup\limits_{(s,\tau) \in I_k\cap\mathcal{R}} Z(s,\tau) \leq w} - \pkl*{\sup\limits_{(s,\tau) \in I_k} Z(s,\tau) \leq w }\\
    & \leq \pkl*{w-\frac{\eta}{w}<\sup\limits_{(s,\tau) \in I_k\cap\mathcal{R}}Z(s,\tau) \leq w } + \pkl*{\sup\limits_{(s,\tau) \in I_k\cap\mathcal{R}} Z(s,\tau) \leq w-\frac{\eta}{w}, \sup\limits_{(s,\tau) \in I_k} Z(s,\tau) > w}\\
    &=:{\mathcal Q}''_1(u) + {\mathcal Q}''_2(u).
\end{align*}
The estimate preceding
\cite[Lemma~6]{husler2004limit} and the discretization
estimate in \cite[Lemma~5]{husler2004limit}, applied to
the block length $n(u)-\delta$, give, with $\eta=d^H$ and
$\varphi_1$ the standard normal density,
\BQNY
\mathcal Q''_1(u)
&\leq&C\eta n(u)\varphi_1(Au^{1-H})u^{2(1-H)^2/H},\\
\mathcal Q''_2(u)
&\leq&C d^H n(u)\varphi_1(Au^{1-H})u^{2(1-H)^2/H}.
\EQNY

Hence, as $u \to \infty,$
\BQN\label{eq.7}
    \quad\quad \pkl*{ \sup\limits_{(s,\tau) \in I_k\cap\mathcal{R}} Z(s,\tau) \leq w } - \pkl*{ \sup\limits_{(s,\tau) \in I_k} Z(s,\tau) \leq w } = O\left(d^Hn(u) \varphi_1(Au^{1-H}) u^{\frac{2(1-H)^2}{H}}\right).
\EQN
Now observe that
\BQNY
    0 &\leq& \left(1-\mathfrak{p}_u\bigg(\bigcup_{k \leq K_x(u)} I_k\cap {\mathcal R}\bigg)\right)-\left(1-\mathfrak{p}_u\bigg(\bigcup_{k \leq K_x(u)} I_k\bigg) \right)\\
    &\leq& \sum\limits_{k \leq K_x(u)}\bigg(\big(1-\qq{\mathfrak{p}_u(I_k\cap{\mathcal R})\big)}-\big(1-\mathfrak{p}_u(I_k)\big)\bigg)\\
    &=& K_x(u) \bigg(\big(1-\qq{\mathfrak{p}_u(I_1\cap{\mathcal R})\big)}-\big(1-\mathfrak{p}_u(I_1)\big)\bigg).
\EQNY
Now using \eqref{eq.7}, we obtain
    \BQNY
    K_x(u) \bigg(\big(1-\qq{\mathfrak{p}_u(I_1\cap{\mathcal R})\big)}-\big(1-\mathfrak{p}_u(I_1)\big)\bigg)&\leq& O\left(K_x(u) \,d^H\,n(u)\, \varphi_1(Au^{1-H}) \,u^{\frac{2(1-H)^2}{H}}\right) \\&=& O\left(x \,d^{H}\,N(u)\, \varphi_1(Au^{1-H}) \,u^{\frac{2(1-H)^2}{H}-1}\right)\\
    &\leq& O\left(A_\infty d^{H}N(u) \,\varphi_1(Au^{1-H}) \,u^{h}\right) = O(A_{\infty}d^{H}) = o(1),
\EQNY
uniformly in $x \in [A_0, A_\infty],$ as $u \to \infty.$ We conclude that \eqref{step.3} holds.
\newline \SYMB {\textit{Proof of Step $4.$}}
Let $r(s, \tau, s', \tau')$ denote the correlation function of $Z(s,\tau)$: recalling that $\nu(\tau)$ was defined as $ \tau^{-H}+c \tau^{1-H}$,
\BQNY
    r(s, \tau, s', \tau') := \ev{Z(s,\tau) Z(s', \tau')\nu(\tau)\nu(\tau')}.
\EQNY
Applying Berman's comparison lemma (see, e.g.
\cite{leadbetter2012extremes}), with $r_{zz'}=r(z,z')$, gives
\begin{align*}
&\left|1-\mathfrak p_u\left(\bigcup_{k\leq K_x(u)}(I_k\cap\mathcal R)\right)
-\prod_{k=1}^{K_x(u)}(1-\mathfrak p_u(I_k\cap\mathcal R))\right|\\
&\leq C_\rho\sum_{k\ne k'}\sum_{\substack{z=(s,\tau)\in I_k\cap\mathcal R\\z'=(s',\tau')\in I_{k'}\cap\mathcal R}}
|r_{zz'}|\exp\left(-\frac{(\nu(\tau)^2+\nu(\tau')^2)u^{2(1-H)}}{2(1+|r_{zz'}|)}\right)\\
&\leq C_\rho\sum_{k\ne k'}\sum_{\substack{z\in I_k\cap\mathcal R\\z'\in I_{k'}\cap\mathcal R}}
|r_{zz'}|\exp\left(-\frac{A^2u^{2(1-H)}}{1+|r_{zz'}|}\right)=:\widetilde S_N.
\end{align*}
Next, our objective is to extend the claim of  \cite[Lemma 8]{husler2004limit} to uniform convergence, i.e., we aim to show that, uniformly in $x \in [A_0, A_\infty],$
\BQNY
    \widetilde{S}_N = o(1),\quad u\to\infty.
\EQNY

Uniformly for $\tau,\tau'\in J(\tau_0)$ and $|s-s'|\geq\delta$,
we can choose $\rho\in(0,1)$ such that
$|r(s,\tau,s',\tau')|\leq\rho<1$ for all sufficiently large $u$;
see also \cite[proof of Lemma 8]{husler2004limit}.
Let $0<\mu<\frac{1-\rho}{1+\rho}$ and $\tilde{N} := xN(u)/u.$ We divide the sum into two partial sums $\widetilde{S}_{N,1}$ and $\widetilde{S}_{N,2}$, the former corresponding to $|s_{k,l}-s_{k',l'}|<\tilde{N}^\mu$ and the latter to $|s_{k,l}-s_{k',l'}| \geq \tilde{N}^\mu$.
\begin{itemize}
\item[$\circ$] {\textit{Sum $\widetilde{S}_{N,1}.$}} Note that the sum $\widetilde{S}_{N,1}$ has at most $C\tilde{N}^{1+\mu}(2\tau^{*}(u))^2/q^4$ contributions, corresponding to the points
\BQNY
    (s_{k,l}, \tau_j), (s_{k',l'}, \tau'_{j}) \in \bigcup\limits_{k \leq K_x(u)} I_k.
\EQNY
Thus, we have the following upper bound for $\widetilde{S}_{N,1}$:
\begin{align*}
\widetilde{S}_{N,1}
&\le C\rho \frac{\tilde{N}^{1+\mu} (2 \tau^{*}(u))^2}{q^4}
\exp\!\left(-\frac{A^2 u^{2(1-H)}}{1+\rho}\right) \\
&\le 4C\rho\, e^{(1+\mu)\log x}
\exp\!\left((1+\mu)\log\frac{N(u)}{u}
+ 2\log\frac{\tau^{*}(u)}{q^2}
- \frac{2(1+o(1))\log N(u)}{1+\rho}\right) \\
&\le 4C\rho A_\infty^{1+\mu}
\exp\!\Bigg(-\log N(u)\Bigg[
\frac{2(1+o(1))}{1+\rho}
- (1+\mu)\!\left(1-\frac{\log u}{\log N(u)}\right) \\
&\hspace{4.2cm}
- 2\frac{\log(\tau^{*}(u)/q^2)}{\log N(u)}
\Bigg]\Bigg) \\
&=\exp\left(-\left[\frac2{1+\rho}-(1+\mu)+o(1)\right]\log N(u)\right)=o(1).
\end{align*}
uniformly in $x \in [A_0, A_\infty]$; here we have been using
$\log(\tau^{*}(u)/q^2) = o(\log(N(u))),$ $\log(u) = O(\log(\log(N(u))))=o(\log(N(u)))$ and $1+\mu<\frac{2}{1+\rho}$.
\item[$\circ$]    {\textit{Sum $\widetilde{S}_{N,2}.$}} Observe that the sum $\widetilde{S}_{N,2}$ \qq{has at most $C(2\tilde{N}\,\tau^{*}(u))^2/q^4$ components.}
\dd{Further, again following  \cite[Lemma 8]{husler2004limit},
uniformly for $\tau,\tau'\in J(\tau_0)$, for sufficiently large $u$ and $H\neq1/2$
\BQNY
    \sup\limits_{|s_{k,l}-s_{k',l'}|\geq \tilde{N}^\mu}|r(s_{k,l},\tau,s_{k',l'},\tau')| \leq C \tilde{N}^{\mu \lambda}
\EQNY
with $\lambda = 2(H-1)<0$ and some positive constant $C$. For $H=1/2$, due to the independence of increments of Brownian motion,
$r(s_{k,l},\tau,s_{k',l'},\tau')=0$ if $|s_{k,l}-s_{k',l'}|\geq \tilde{N}^\mu$.
}

Thus, we have the following upper bound for $\widetilde{S}_{N,2}:$
    \begin{align*}
\widetilde{S}_{N,2}
&\le C \tilde{N}^{\mu\lambda}
\frac{(2\tilde{N}\tau^{*}(u))^2}{q^4}
\exp\!\left(-\frac{A^2 u^{2(1-H)}}{1+C\tilde{N}^{\mu\lambda}}\right) \\
&\le 4C \exp\!\Bigg(
(\mu\lambda+2)\log \tilde{N}
+ 2\log\frac{\tau^*(u)}{q^2}
- \frac{2(1+o(1))\log N(u)}{1+C\tilde{N}^{\mu\lambda}}
\Bigg) \\
&\leq C'\exp\left((\mu\lambda+o(1))\log\frac{N(u)}u\right)=o(1).
\end{align*}
uniformly in $x \in [A_0,A_\infty],$ since $\lambda<0.$ If $H=1/2,$ we have $\widetilde{S}_{N,2} = 0.$
\end{itemize}
Upon combining the above, we conclude that, as $u \to \infty,$
$
    \widetilde{S}_N = o(1),
$
uniformly for $x \in [A_0, A_\infty]$, implying that
\eqref{step.4} holds.
\newline
\SYMB {\textit{Proof of Step $5.$}} Using \eqref{eq.7} in combination with the fact that for any $a_k, b_k \in (0, 1), k = 1, \dots, N$ it holds that
\BQNY
    \left|\prod\limits_{k \leq N} a_k -  \prod\limits_{k \leq N} b_k\right| \leq  \sum\limits_{k \leq N} |a_k-b_k|,
\EQNY
we obtain \eqref{step.5} as follows:
\BQNY
    0 &\leq& \prod\limits_{k \leq K_x(u)}\big(1-{\mathfrak p}_u(I_k \cap \mathcal{R})\big)-
    \prod\limits_{k \leq K_x(u)}\big(1-{\mathfrak p}_u(I_k )\big)\\
     &\leq& \sum\limits_{k \leq K_x(u)} \left( \big(1-{\mathfrak p}_u(I_k \cap \mathcal{R})\big) -\big(1-{\mathfrak p}_u(I_k)\big)\right)\\
    &=& K_x(u) \left( \big(1-{\mathfrak p}_u(I_1 \cap \mathcal{R})\big) -\big(1-{\mathfrak p}_u(I_1)\big)\right)= O\left(A_{\infty}d^{H}\right)= o(1),
\EQNY
as $u \to \infty,$ uniformly in $x \in [A_0, A_\infty].$
\newline \SYMB {\textit{Proof of Step $6.$}}
According to  \cite[Corollary 2]{husler2004limit}, we have, as $u \to \infty,$
\BQNY
    K_x(u)\,{\mathfrak p}_u(I_k) &\sim& K_x(u) \,\kappa \, n(u)\, u^{h+1} \,e^{-\tfrac{1}{2}A^2 u^{2(1-H)}} = \left\lfloor{\frac{xN(u)}{n(u)u}}\right\rfloor \kappa  \,n(u)\, u^{h+1} \,e^{-\tfrac{1}{2}A^2 u^{2(1-H)}} \\
    &\sim& \left\lfloor{\frac{x  \frac{1}{\kappa }u^{-h}\,e^{\frac{1}{2}A^2u^{2(1-H)}}}{n(u)u}}\right\rfloor \kappa \, n(u) \,u^{h+1} \,e^{-\tfrac{1}{2}A^2 u^{2(1-H)}} \sim x,
\EQNY
uniformly in $x \in [A_0, A_\infty].$ This asymptotic equivalence implies (\ref{step.6}):
\BQNY
    && \prod\limits_{k=1}^{K_x(u)} \big(1-{\mathfrak p}_u(I_k)\big)
    \sim \left(1- {\mathfrak p}_u(I_k)  \right)^{K_x(u)}\sim \exp\left(-K_x(u) \, {\mathfrak p}_u(I_k)\right)\sim  e^{-x},
\EQNY
uniformly in $x \in [A_0, A_\infty].$ This completes the proof.
\QED


{\small
\bibliographystyle{abbrv}
\bibliography{references}}
\end{document}